\documentclass{article}
\usepackage[backend=bibtex]{biblatex}
\usepackage{mathtools}
\usepackage{amsmath}
\usepackage{amssymb}
\usepackage{stmaryrd}
\usepackage{graphicx}

\numberwithin{table}{section}
\numberwithin{figure}{section}

\newtheorem{proposition}{Proposition}
\newtheorem{remark}{Remark}

\newcommand{\bigpartialderiv}[2]{ \frac{\partial {#1}}{\partial {#2} } }
\newcommand{\bigpartialderivvar}[2]{ \frac{\delta {#1}}{\delta {#2} } }

\title{Entropy-conservative DGSEM for the multi-fluid 5-moment Vlasov-Maxwell-GLM equations}

\author{Daniel Bach, Gregor Gassner}

\date{}

\begin{document}

\maketitle

\begin{abstract}
    We show that the multi-fluid 5-moment Vlasov-Maxwell system with Generalized Lagrange Multiplier (GLM) divergence cleaning can be rewritten into a form using the entropy as conservative variable so that the total energy of the system serves as a mathematical entropy.
    We further derive a source term correction for the fluid entropies proportional to the electric field Lagrange multiplier to make the system energy-conservative.
    Using this, we derive a Discontinuous Galerkin Spectral Element Method (DGSEM) conserving this mathematical entropy by introducing a new energy-conservative flux and using the flux-differencing form of the DGSEM.
    We verify the properties of the new formulation and scheme with numerical results.
\end{abstract}

\section{Introduction}
Plasma simulations are of interest in many applications, for example space physics, astrophysics and fusion research.
The kinetic behavior of a collisionless plasma is described by the Vlasov-Maxwell equations, which model the behavior of one or several fluids with a distribution function in phase space, coupling a Vlasov equation for each fluid with Maxwell's equations.
There are a variety of methods to solve this system.
One popular choice is Particle-in-Cell (PIC) methods, for instance \cite{Kraus2017}, which discretize Vlasov equations using a discrete number of macroparticles, which are then evolved in time, while the electromagnetic fields live on a fixed grid.
Other choices, which are also used in other contexts, are semi-Lagrangian methods \cite{Staniforth1991}, which have a high permissible time step, but are not in general conservative, or Eulerian methods like Finite Volume, Finite Elements, or Discontinuous Galerkin methods, which are subject to the CFL condition for explicit time integration, but are conservative by design.
However, the numerical simulation of this system can be very computationally expensive due to the high dimensionality of the problem.
For one simulation one has to discretize the system in three space, three velocity and the time dimension, leading to a 6+1D domain which increases the time and memory requirements for a simulation substantially.
There are several methods to address this.
One of them is operator splitting, which decouples space and velocity updates to some extent to reduce computational costs, for instance \cite{Grunwald2027}, but often limits the possible order of the underlying scheme.
Another way of reducing computational costs is using low-rank approximations \cite{AllmannKormann2022}, reducing the amount of degrees of freedom needed for representing the distribution functions.
For some applications however, when non-equilibrium dynamics do not play a large role for the behavior of the system a feasible approach is to switch to a fluid description of the system by taking moments of the Vlasov equations in velocity to derive a variety of moment models.
Popular choices for example are the 5-moment and the 10-moment model.
When choosing an appropriate closure the 5-moment model consists of a set of compressible Euler equations for each plasma species, coupled to Maxwell's equations through Lorentz force source terms.\\
To solve this system there are again a variety of methods, though here we focus on high-order methods.
Even though high-order methods can exhibit stability problems in the presence of high gradients or shocks, they are desirable to achieve higher accuracy than lower order methods with the same amount of degrees of freedom.
Even for high-order methods it is desirable to preserve certain properties of the analytical solution, for example entropy inequalities.
In general high-order methods do not preserve entropy inequalities automatically, but high-order methods have been designed that preserve this inequality for a specifically chosen entropy, such as the entropy-stable Summation by Parts (SBP) Finite Difference schemes by Fisher and Carpenter \cite{Fisher2013}.
Based on this Finite Difference ansatz, the entropy stable nodal Discontinuous Galerkin Spectral Element Method (DGSEM) \cite{Gassner2016} was developed.
Given an entropy-conservative flux, one can derive a similar flux-differencing form to Fisher and Carpenter, and combined with an entropy-stable surface flux, this yields an entropy-stable scheme.
This is the ansatz we follow to derive an entropy-conservative method for the 5-moment multi-fluid Vlasov-Maxwell system.
However one drawback of the DGSEM in this context is that it does not preserve the divergence conditions of Maxwell's equations.
To address this, we extend the system with the Generalized Lagrange Multiplier (GLM) divergence cleaning approach of Munz et al. \cite{MUNZ2000484}, which introduces two new conservative variables $\chi_E$ and $\chi_B$, turning the two divergence involutions of Maxwell's equations into evolution equations and uses these to clean divergence errors.
The resulting system is still a strictly hyperbolic system of conservation laws.\\
But before deriving an entropy-conservative scheme, one 
has to find a mathematical entropy for the entire system first.
There have been previous works on entropy-stable schemes for this system \cite{Bhoriya2023, Kumar2012} (relativistic and non-relativistic).
These works mainly focus on the individual fluid entropies.
However when trying to derive an overall conservative (or decreasing, in the case of non-smooth solutions) entropy, it turns out that the usual choices of the individual fluid entropies for the compressible Euler parts and the electromagnetic energy for the Maxwell part are together not a conservative entropy of the system due to the Lorentz force source terms.
When considering the GLM variables, we also get another source term for this entropy candidate.\\
To find an overall conservative entropy to the system, we will proceed as follows:
In section 2 we introduce the full 5-moment system in both variants with and without GLM-terms with the mathematical entropy candidates for the Euler and the Maxwell part respectively. 
Then we introduce the Hamiltonian formulation of Maxwell's equations and reformulate the Euler part in their entropy variant with a Hamiltonian structure according to Morrison \cite{Morrison1998}.
We further show that the fluid energy density is a mathematical entropy of the homogeneous reformulated Euler system and that the total system energy density is a mathematical entropy for the overall system and derive an additional source term for restoring conservation in the GLM-case.
In section 3 we introduce the DGSEM with flux-differencing guaranteeing entropy-conservation with appropriate numerical fluxes and derive a new numerical flux for the Euler part of the system conserving the fluid energy.
In section 4 we validate our method on standard test cases, testing convergence, semi-discrete conservation of the mathematical entropy, and test the scheme with an Orszag-Tang vortex variant.
Section 5 concludes the paper.

\section{5-Moment-Equations}
The multi-fluid 5-moment Vlasov-Maxwell equations for fluid species $\alpha \in \{1, \dots, m\}$ is a hyperbolic balance law consisting of several blocks of equations that are only coupled via source terms.
For each species we have a set of Euler equations together with a Lorentz force source term
\begin{align}
    \label{eq:mass_conservation}
    \bigpartialderiv{\rho_\alpha}{t} + \nabla \cdot \left(\rho_\alpha \vec{v}_\alpha\right) &= 0, \\
    \bigpartialderiv{\rho_\alpha \vec{v}_\alpha}{t} + \nabla \cdot \left(\rho_\alpha \vec{v}_\alpha \vec{v}_\alpha^T + p_\alpha I_3\right) &= \frac{q_\alpha}{m_\alpha}\rho_\alpha \left(E + \vec{v}_\alpha \times B \right), \\
    \label{eq:energy}
    \bigpartialderiv{\rho_\alpha e_\alpha}{t} + \nabla \cdot \left(\left(\rho_\alpha e_\alpha + p_\alpha\right)\vec{v}_\alpha\right) &= \frac{q_\alpha}{m_\alpha}\rho_\alpha \left( E \cdot \vec{v}_\alpha  \right),
\end{align}
where the operator $\nabla \cdot$ is always applied row-wise.
Here $q_\alpha$ is the charge per particle and $m_\alpha$ is the mass per particle for each species $\alpha$ and the quantity $\frac{q_\alpha}{m_\alpha}$ is also called the charge-to-mass ratio of the species.
The pressure $p_\alpha$ is defined via the ideal gas law for each species
\begin{equation}
    \label{eq:ideal_gas_law}
    \rho_\alpha e_\alpha = \frac{\rho_\alpha |\vec{v_\alpha}|^2}{2} + \frac{p_\alpha}{\gamma_\alpha - 1},
\end{equation}
where $\gamma_\alpha$ is the adiabatic coefficient for species $\alpha$.
To close the system we have Maxwell's equations modelling the electric and the magnetic field
\begin{align}
    \label{eq:ampere}
    \bigpartialderiv{\vec{E}}{t} - c^2 \nabla \times \vec{B} &= -\frac{\vec{J}}{\epsilon_0},\\
    \label{eq:faraday}
    \bigpartialderiv{\vec{B}}{t} + \nabla \times \vec{E} &= 0,\\
    \label{eq:gauss}
    \nabla \cdot \vec{E} &= \frac{\rho^c}{\epsilon_0},\\
    \label{eq:gauss_magnetism}
    c^2 \nabla \cdot \vec{B} &= 0,
\end{align}
with the charge density $\rho^c$ and the current density $\vec{J}$ given by linear combinations of the species' densities and momenta respectively:
\begin{align}
    \rho^c &= \sum_{\alpha = 1}^m \frac{q_\alpha}{m_\alpha} \rho_\alpha, \\
    \vec{J} &= \sum_{\alpha = 1}^m \frac{q_\alpha}{m_\alpha} \rho_\alpha \vec{v}_\alpha.
\end{align}
The Euler equations of each species are only directly coupled to Maxwell's equations, while Maxwell's equations are coupled with the Euler equations for every species at once.\\
If we multiply the mass conservation equations of each species with its respective charge-to-mass ratio and sum over all the species we obtain the charge conservation equation
\begin{equation}
    \label{eq:charge_conservation}
    \bigpartialderiv{\rho^c}{t} + \nabla \cdot \vec{J} = 0.
\end{equation}
Using the charge conservation, it is straightforward to show that fields $\vec{E}$ and $\vec{B}$ fulfilling the divergence involutions \eqref{eq:gauss} and \eqref{eq:gauss_magnetism} at the initial time $T = 0$ will also fulfil them at all future times.\\
However numerical schemes usually only discretize the evolution equations \eqref{eq:ampere} and \eqref{eq:faraday}.
Numerical errors can then violate the involution constraints and these divergence errors can accumulate in time.
To address this, Munz et al. \cite{MUNZ2000484} introduced a divergence cleaning method, the so-called Generalized Lagrange Multiplier (GLM) method preserving the full hyperbolic character of the system.
The method adds two additional variables $\chi_E$ and $\chi_B$, turning the divergence involution equations \eqref{eq:gauss} and \eqref{eq:gauss_magnetism} into evolution equations.
Cleaning terms proportional to the gradients of these variables are then added to the field evolution equations, resulting in the GLM-Maxwell system
\begin{align}
    \bigpartialderiv{\vec{E}}{t} - c^2 \nabla \times \vec{B} + l_E c^2 \nabla \chi_E &= -\frac{\vec{J}}{\epsilon_0},\\
    \bigpartialderiv{\vec{B}}{t} + \nabla \times \vec{E}  + l_B \nabla \chi_B &= 0,\\
    \label{eq:chi_E_evolution}
   \bigpartialderiv{\chi_E}{t} + l_E \nabla \cdot \vec{E} &= l_E \frac{\rho^c}{\epsilon_0},\\
    \bigpartialderiv{\chi_B}{t} + l_B c^2 \nabla \cdot \vec{B} &= 0.
\end{align}
We use here a symmetrized version of the GLM-Maxwell system from \cite{MUNZ2000484} where the cleaning speed factors $l_E$ and $l_B$ appear in both the Lagrange multiplier and the field evolution equations, while they do appear squared, but only in the Lagrange multiplier evolution equations in the original paper.
We choose this version for an extension of the electromagnetic energy to the GLM variant that does not depend on $l_E$ and $l_B$ in the next subsection.
In the original version such an extension of the energy definition depends on $l_E^{-1}$ and $l_B^{-1}$, causing the energy to become infinite for non-zero $\chi_E$ or $\chi_B$ for $l_E \rightarrow 0$ or $l_B \rightarrow 0$.\\
We can also write the GLM-Maxwell equations in conservation law form
\begin{equation}
    \bigpartialderiv{U_{\text{EM}}}{t} + \nabla \cdot F_{\text{EM}}(U_{\text{EM}}) = S_{\text{EM}}
\end{equation}
with
\begin{equation}
    U_{\text{EM}} = \begin{pmatrix}
        \vec{E}\\
        \vec{B}\\
        \chi_E\\
        \chi_B
    \end{pmatrix},
    S_{\text{EM}} = \begin{pmatrix}
        -\frac{\vec{J}}{\epsilon_0}\\
        \vec{0}\\
        l_E \frac{\rho^c}{\epsilon_0}\\
        0
    \end{pmatrix},
    F_{\text{EM}} = \begin{pmatrix}
        l_E c^2 \chi_E & -c^2 B_3 & c^2 B_2 \\
        c^2 B_3 & l_E c^2 \chi_E & - c^2 B_1 \\
        - c^2 B_2 & c^2 B_1 & l_E c^2 \chi_E \\
        l_B \chi_B & E_3 & -E_2 \\
        -E_3 & l_B \chi_B & E_1 \\
        E_2 & -E_1 & l_B \chi_B \\
        l_E E_1 & l_E E_2 & l_E E_3 \\
        l_B c^2 B_1 & l_B c^2 B_2 & l_B c^2 B_3 \\
    \end{pmatrix}.
\end{equation}

\subsection{System Entropy}

We want a mathematical entropy for the entire system, meaning we want a pair $\left(s, Q\right)$, where $s$ is a strictly convex function in all conservative variables and $Q$ is a flux function depending on $s$ so that for smooth solutions we have
\begin{equation}
    \bigpartialderiv{s}{t} + \nabla \cdot Q(s) = 0,
\end{equation}
meaning that $s$ itself obeys a conservation law in case of a smooth solution.
Since the different blocks of the 5-moment system are only coupled via source terms, it is a natural approach to look for mathematical entropies for each individual block and then add them together.\\
For the Euler equations we have the negative thermodynamic entropy
\begin{equation}
    \label{eq:thermodynamic_entropy}
    s_{\alpha} = -\ln\left(\frac{p_\alpha}{p_0}\left(\frac{\rho_0}{\rho_\alpha}\right)^{\gamma_\alpha}\right)\frac{R_\alpha \rho_\alpha}{\gamma_\alpha - 1},
\end{equation}
where $R_\alpha$ is the gas constant of the species.
The function $s_\alpha$ is strictly convex in the conservative variables of the Euler equations.
We also obtain for smooth solutions of the 5-moment system
\begin{equation}
    \bigpartialderiv{s_\alpha}{t} + \nabla \cdot \left(s_\alpha \vec{v}_\alpha\right) = 0,
\end{equation}
by multiplying the entropy variables
\begin{align}
    \bigpartialderiv{s_\alpha}{\rho_\alpha} &= R_\alpha \left(\frac{\gamma_\alpha - \ln\left(\frac{p_\alpha}{p_0}\left(\frac{\rho_0}{\rho_\alpha}\right)^{\gamma_\alpha}\right)}{\gamma_\alpha - 1} - \frac{\rho_\alpha}{p_\alpha} \frac{v_\alpha \cdot v_\alpha}{2}\right), \\
    \bigpartialderiv{s_\alpha}{\rho_\alpha v_{\alpha, i}} &= R_\alpha \frac{\rho_\alpha v_{\alpha, i}}{p_\alpha}, \\
    \bigpartialderiv{s_\alpha}{\rho_\alpha e_\alpha} &= - R_\alpha \frac{\rho_{\alpha}}{p_\alpha},
\end{align}
with the conservative equations \eqref{eq:mass_conservation}-\eqref{eq:energy}, where the Lorentz force source terms cancel out.
For the GLM-Maxwell equations we have the generalized electromagnetic energy as a mathematical entropy candidate
\begin{equation}
    s_{\text{EM}} = \frac{1}{2}\left( \epsilon_0 |E|^2 + \frac{|B|^2}{\mu_0} + \frac{\chi_E^2}{\mu_0} + \epsilon_0\chi_B^2 \right),
\end{equation}
which is strictly convex in all conservative variables of the GLM-Maxwell equations, with the entropy variables
\begin{align}
    \bigpartialderiv{s_\text{EM}}{E_i} &= \epsilon_0 E_i, \\ 
    \bigpartialderiv{s_\text{EM}}{B_i} &= \frac{1}{\mu_0} B_i, \\ 
    \bigpartialderiv{s_\text{EM}}{\chi_E} &= \frac{1}{\mu_0} \chi_E, \\ 
    \bigpartialderiv{s_\text{EM}}{\chi_B} &= \epsilon_0 \chi_B.  
\end{align}
Multiplying the entropy variables with the conservative equations yields
\begin{equation}
    \bigpartialderiv{s_\text{EM}}{t} + \nabla \cdot \left(\frac{1}{\mu_0}\left(\vec{E} \times \vec{B} + l_E \chi_E \vec{E} + l_B \chi_{B} \vec{B} \right) \right)= - \vec{J} \cdot \vec{E} + l_E c^2 \rho^c \chi_E.
\end{equation}
The first term is due to the energy exchange between the fluids and the electromagnetic fields.
This can be addressed by adding the fluid energies to the electromagnetic energy to account for both sides of the balance:
\begin{equation}
    s_{\text{en}} \vcentcolon = s_{\text{EM}} + \sum_{\alpha = 1}^m \rho_\alpha e_\alpha,
\end{equation}
which is strictly convex in the electromagnetic variables and convex in the fluid variables.
The total energy density fulfills the balance law
\begin{equation}
    \label{eq:total_energy_source_term}
    \begin{split}
        \bigpartialderiv{s_\text{en}}{t} + \nabla \cdot \left(\vec{E} \times \vec{B} + l_E \chi_E \vec{E} + l_B \chi_{B} \vec{B} + \right.  & \left. \sum_{\alpha = 1}^m \left(\rho_\alpha e_\alpha + p_\alpha\right) \vec{v}_\alpha \right) \\
        = &l_E c^2 \rho^c \chi_E,
    \end{split}
\end{equation}
where the source term vanishes for exact solutions, but can become non-zero due to numerical divergence errors.
However the quantity $s_\text{EM}$ is an energy density and the $s_\alpha$ are entropy densities.
It is not clear what physical meaning adding them together would have.
Also we will want to introduce some correction term in the fluid source terms of our equations that is proportional to $\chi_E$ to cancel out the source term for the global energy.
However, if we add $s_{\text{en}}$ and $s_\alpha$ together, we might inadvertently convert energy and entropy density into each other.

\subsection{Hamiltonian Formulation of the Subsystems}
Given the problems mentioned in the last subsection, we aim to reformulate the 5-moment system.
To do this, we note that the homogeneous GLM-Maxwell system is induced by the generalized electromagnetic energy as the Hamiltonian 
\begin{equation}
    H_{\text{EM}} = \frac{1}{2}\int_\Omega \left( \epsilon_0 |E|^2 + \frac{|B|^2}{\mu_0}+ \frac{\chi_E^2}{\mu_0} + \epsilon_0\chi_B^2 \right),
\end{equation}
and the Poisson bracket
\begin{equation}
    \label{eq:EM_Poisson}
    \begin{split}
        &\{F,G\}_{EM} = - \frac{1}{\epsilon_0} \int_\Omega \left[\left( \bigpartialderivvar{G}{B} \cdot \nabla \times \bigpartialderivvar{F}{E} - \bigpartialderivvar{F}{B} \cdot \nabla \times \bigpartialderivvar{G}{E} \right) \right.\\
        &\left. + l_E \left(\bigpartialderivvar{G}{\chi_E} \nabla \cdot \bigpartialderivvar{F}{E} - \bigpartialderivvar{F}{\chi_E} \nabla \cdot \bigpartialderivvar{G}{E}\right)
        + l_B \left(\bigpartialderivvar{G}{\chi_B} \nabla \cdot \bigpartialderivvar{F}{B}  - \bigpartialderivvar{F}{\chi_B} \nabla \cdot \bigpartialderivvar{G}{B}\right)\right],
    \end{split}
\end{equation}
where $\bigpartialderivvar{F}{X}$ denotes the functional derivative.
A Poisson bracket $\{\cdot,\cdot\}$ is a bi-linear, anti-symmetric functional that fulfills the Jacobi identity
\begin{equation}
    \label{eq:jacobi_identity}
    \{X,\{Y,Z\}\} + \{Y,\{Z,X\}\} + \{Z,\{X,Y\}\} = 0.
\end{equation}
The time evolution of a functional $F$ is given by
\begin{equation}
    \label{eq:functional_time_evolution}
    \bigpartialderiv{F}{t} = \{F,H\},
\end{equation}
guaranteeing 
\begin{equation}
    \bigpartialderiv{H}{t} = \{H,H\} = 0,
\end{equation}
as a consequence of the anti-symmetry of the Poisson bracket.
Note that the Maxwell equations have a similar Poisson structure obtained by omitting all terms related to the Lagrange multipliers in both the Hamiltonian and the Poisson bracket.
Note the relation between the Hamiltonian and the mathematical entropy
\begin{equation}
    \label{eq:maxwell_hamiltonian_entropy}
    H_{\text{EM}} = \int_\Omega s_{\text{EM}}.
\end{equation}
The compressible Euler equations also have a Hamiltonian structure.
For smooth solutions we can re-write the Euler equations according to Morrison \cite{Morrison1998} as
\begin{align}
    \label{eq:mass_equation}
    \bigpartialderiv{\rho_\alpha}{t} + \nabla \cdot \left(\rho_\alpha \vec{v}_\alpha\right) &= 0, \\
    \label{eq:momentum_equation}
    \bigpartialderiv{\rho_\alpha \vec{v}_\alpha}{t} + \nabla \cdot \left(\rho_\alpha \vec{v}_\alpha \vec{v}_\alpha^T + p_\alpha I_3\right) &= \frac{q_\alpha}{m_\alpha}\rho_\alpha \left(E + \vec{v}_\alpha \times B \right), \\
    \label{eq:entropy_equation}
    \bigpartialderiv{\rho_\alpha \sigma_\alpha}{t} + \nabla \cdot \left(\rho_\alpha \sigma_\alpha \vec{v}_\alpha\right) &= 0,
\end{align}
with $\sigma_\alpha = - s_\alpha$.
The Lorentz source term for the momentum does not change since the first two equations are the same as in the original compressible Euler equations, while we already know that the source term for the entropy cancels out.
Also according to Morrison the compressible Euler equations in this form have the Poisson bracket
\begin{equation}
    \label{eq:Euler_Poisson}
    \begin{split}
        \{F,G\}_\alpha = -\int_\Omega &\left[\sum_{i=1}^3 \sum_{j=1}^3 \rho_{\alpha} v_{\alpha, i} \left(\bigpartialderivvar{F}{\rho_{\alpha} v_{\alpha, j}}\bigpartialderiv{}{x_j}\bigpartialderivvar{G}{\rho_{\alpha} v_{\alpha, i}}
        - \bigpartialderivvar{G}{\rho_{\alpha} v_{\alpha, j}}\bigpartialderiv{}{x_j}\bigpartialderivvar{F}{\rho_{\alpha} v_{\alpha, i}} \right) \right. \\
        &\left. + \rho_\alpha \left(\bigpartialderivvar{F}{\rho_\alpha \vec{v}_\alpha} \cdot \nabla \bigpartialderivvar{G}{\rho_\alpha} - \bigpartialderivvar{G}{\rho_\alpha \vec{v}_\alpha} \cdot \nabla \bigpartialderivvar{F}{\rho_\alpha}\right) \right.\\
        &\left. + \sigma_\alpha \left(\bigpartialderivvar{F}{\rho_\alpha \vec{v}_\alpha} \cdot \nabla \bigpartialderivvar{G}{\sigma_\alpha} - \bigpartialderivvar{G}{\rho_\alpha \vec{v}_\alpha} \cdot \nabla \bigpartialderivvar{F}{\sigma_\alpha}\right)\right],
    \end{split}
\end{equation}
and the total fluid energy as Hamiltonian:
\begin{equation}
    H_{\alpha} = \int_\Omega \left(\frac{\left|\rho_\alpha \vec{v}_\alpha \right|^2}{2 \rho_\alpha} + \frac{1}{\gamma_\alpha - 1} \rho_\alpha^{\gamma_\alpha} \exp{\left(\frac{\sigma_\alpha}{\rho_\alpha}\right)}\right) =  \int_\Omega \rho_\alpha e_\alpha,
\end{equation}
where we again use the ideal gas equation of state \eqref{eq:ideal_gas_law}.
We now aim to obtain a relation between mathematical entropy and the Hamiltonian similar to \eqref{eq:maxwell_hamiltonian_entropy}, meaning that $\rho_\alpha e_\alpha$ is a mathematical entropy for the reformulated compressible Euler system.
We already know that $\rho e$ is a conserved variable for smooth solutions with the flux function $\left(\rho e + p\right) \vec{v}$, so we only need to prove strict convexity of the energy.
\begin{proposition}
The total fluid energy for one species given by 
\begin{equation}
    \rho e = \frac{|\rho \vec{v}|^2}{2 \rho} +  \frac{p}{\gamma - 1} = \frac{|\rho \vec{v}|^2}{2 \rho} +  \left(\gamma - 1\right)^{-1} \frac{p_0}{\rho_0^\gamma} \rho^\gamma \exp \left( \frac{\rho \sigma}{\rho}\right)
\end{equation}
is a strictly convex function in the variables $\rho$, $\rho \vec{v}$, and $\rho \sigma$ for $1 < \gamma$. Therefore it is a mathematical entropy for these $\gamma$-values for Euler's equations in entropy form with the entropy flux $\left(\rho e + p\right) \vec{v}$.
\end{proposition}
\textbf{Proof:}
The entropy variables are
\begin{align}
	\label{eq:entropy_var_density}
    \bigpartialderiv{\rho e}{\rho} = &\frac{\gamma}{\gamma - 1} \frac{p_0}{\rho_0^\gamma} \rho^{\gamma-1} \exp \left( \frac{\rho \sigma}{\rho}\right)
    - \frac{1}{\gamma - 1} \frac{p_0}{\rho_0^\gamma} \rho^{\gamma-2} \left(\rho \sigma\right) \exp \left( \frac{\rho \sigma}{\rho}\right) -\frac{|v|^2}{2}, \\
    \label{eq:entropy_var_momentum}
    \bigpartialderiv{\rho e}{\rho v_i} = &v_i = \frac{\rho v_i}{\rho},\\
    \label{eq:entropy_var_entropy}
    \bigpartialderiv{\rho e}{\rho \sigma} = &\frac{1}{\gamma - 1} \frac{p_0}{\rho_0^\gamma} \rho^{\gamma-1} \exp \left( \frac{\rho \sigma}{\rho}\right), 
\end{align}
and the Hessian of $\rho e$ therefore reads
\begin{equation}
    H = \begin{pmatrix}
    H_{\rho, \rho} & -\frac{v_1}{\rho} & -\frac{v_2}{\rho} & -\frac{v_3}{\rho} & H_{\rho, \rho \sigma} \\
    -\frac{v_1}{\rho} & \frac{1}{\rho} & 0 & 0 & 0 \\
    -\frac{v_2}{\rho} & 0 & \frac{1}{\rho} & 0 & 0 \\
    -\frac{v_3}{\rho} & 0 & 0 & \frac{1}{\rho} & 0 \\
    H_{\rho \sigma, \rho} & 0 & 0 & 0 & H_{\rho \sigma, \rho \sigma} \\
    \end{pmatrix},
\end{equation}
with
\begin{align}
    H_{\rho, \rho} & = \frac{|v|^2}{\rho} + \frac{p_0}{\rho_0^\gamma} \exp \left( \frac{\rho \sigma}{\rho}\right) \rho^{\gamma - 2} \left(\gamma - 2 \sigma + \frac{\sigma^2}{\gamma - 1}\right), \\
    H_{\rho, \rho \sigma} & = H_{\rho \sigma, \rho} = \frac{p_0}{\rho_0^\gamma} \rho^{\gamma - 2} \exp \left( \frac{\rho \sigma}{\rho}\right) \left(1-\frac{\sigma}{\gamma - 1}\right),\\
    H_{\rho \sigma, \rho \sigma} & = \left(\gamma - 1\right)^{-1} \frac{p_0}{\rho_0^\gamma} \rho^{\gamma - 2} \exp \left( \frac{\rho \sigma}{\rho}\right).
\end{align}
Since the matrix is symmetric, we can check that all leading principal minors have positive determinant.
For $\det \left(H_{1:1, 1:1}\right) = H_{\rho, \rho}$ we find that $H_{\rho, \rho}$ is positive if $\left(\gamma \left(\gamma - 1\right) - 2 \left(\gamma - 1\right) \sigma + \sigma^2\right)$ is.
For $\gamma > 1$ the polynomial in $\sigma$ is positive for $\sigma = 0$ and we also find that it has no real roots in this case.\\
For $\det (H_{1:i, 1:i})$ in the case $i \in \{2,3,4\}$ we write $H_{\rho, \rho} = R + S$ with
\begin{align}
    R &= \frac{|v|^2}{2\rho}, \\
    S &= \frac{p_0}{\rho_0^\gamma} \exp \left( \frac{\rho \sigma}{\rho}\right) \rho^{\gamma - 2} \left(\gamma  - 2  \sigma + \frac{\sigma^2}{\gamma - 1}\right).
\end{align}
We know that $S > 0$ for $\gamma > 1$ from the reasoning outlined above and developing the first row we have
\begin{equation}
    \det \left( H_{1:i,1:i}\right) = \frac{S}{\rho^i} + \frac{|v|^2}{\rho^{i+1}} - \sum_{j = 1}^i \frac{v_j^2}{\rho^{i+1}} \ge \frac{S}{\rho^i} > 0.
\end{equation}
For $\det \left( H \right)$ we expand the last row and obtain after expanding the fourth column for the matrix in the $H_{\rho,\rho \sigma}$ term again
\begin{equation}
    \det \left(H\right) = H_{\rho \sigma,\rho \sigma} \frac{S}{\rho^4} - H_{\rho,\rho \sigma}^2 \frac{1}{\rho^3}.
\end{equation}
Inserting the definitions this results in
\begin{equation}
    \begin{split}
        \det \left(H\right) =& \left(\frac{p_0}{\rho_0^\gamma} \exp \left( \frac{\rho \sigma}{\rho}\right)\right)^2 \rho^{2\gamma - 7}\\
        &\left( \left(\gamma - 1\right)^{-1}\left(\gamma  - 2  \sigma + \frac{\sigma^2}{\gamma - 1}\right) - \left(1-\frac{\sigma}{\gamma - 1}\right)^2 \right).
    \end{split}
\end{equation}
Since the factor outside the last brackets is always positive, we only need to prove the positivity of the polynomial in brackets for all $\sigma$.
We have
\begin{equation}
\label{eq:hessian_polynomial}
\begin{split}
&\left( \left(\gamma - 1\right)^{-1}\left(\gamma  - 2  \sigma + \frac{\sigma^2}{\gamma - 1}\right) - \left(1-\frac{\sigma}{\gamma - 1}\right)^2 \right)\\
= &\left(\gamma - 1\right)^{-1} > 0,
\end{split}
\end{equation}
which completes the proof.
\begin{remark}
    The proof holds also for the 1D and 2D compressible Euler equations with the same restriction $1 < \gamma$.
\end{remark}
We still have to consider the source terms of our system.
An anti-symmetric addition in a similar form to the Poisson bracket of the homogeneous system inducing the non-GLM source terms reads
\begin{equation}
    \label{eq:Source_Bracket}
    \begin{split}
         \left[F,G\right]_{sc, \alpha} &= \frac{1}{\epsilon_0} \frac{q_\alpha}{m_\alpha} \int_\Omega \rho_\alpha \bigpartialderivvar{F}{\rho_\alpha \vec{v}_\alpha} \cdot \bigpartialderivvar{G}{E} - \rho_\alpha \bigpartialderivvar{F}{E} \cdot \bigpartialderivvar{G}{\rho_\alpha \vec{v}_\alpha} \\
        &+ \frac{q_\alpha}{m_\alpha} \int_\Omega 
        \rho_\alpha B \cdot \bigpartialderivvar{F}{\rho_\alpha \vec{v}_\alpha} \times \bigpartialderivvar{G}{\rho_\alpha \vec{v}_\alpha}.
    \end{split}
\end{equation}
Note that the induced term in the magnetic field of the above bracket is proportional to the cross product between the momentum and velocity and therefore vanishes.
According to Spencer et al. \cite{Spencer1982} the sum of the brackets in Eqs. \eqref{eq:EM_Poisson} without the last two terms relating to the GLM variables, \eqref{eq:Euler_Poisson} and \eqref{eq:Source_Bracket} is a Poisson bracket for the 5-moment system without GLM terms.
However, similar to the Poisson bracket for the kinetic Vlasov-Maxwell equations, this only holds if $\nabla \cdot \vec{B} = 0$.
See for this the Appendix in Morrison \cite{Morrison2013}.
There the dependence of the Jacobi identity on the divergence of the magnetic field is shown.
A very similar calculation obtains the same for the 5-moment system.
When solving the equations discretely, we lose this property if we do not preserve the divergence condition exactly.
If we add the GLM terms of the bracket in Eq. \eqref{eq:EM_Poisson} back in, the Jacobi identity also breaks since we get terms proportional to
\begin{equation}
    \bigpartialderivvar{F}{\chi_B}
    \nabla \cdot \left(\bigpartialderivvar{G}{\rho_\alpha \vec{v}_\alpha} \times \bigpartialderivvar{H}{\rho_\alpha \vec{v}_\alpha}\right),
\end{equation}
cyclic in $F$, $G$ and $H$, when computing the left side of Eq. \eqref{eq:jacobi_identity}.
These terms do not cancel out with other terms and therefore the Jacobi identity is not fulfilled.
However due to the anti-symmetry, we still have the conservation of the total energy
\begin{equation}
    E_{total} = H_{EM} + \sum_\alpha H_\alpha = \int_\Omega \left(s_{EM} + \sum_\alpha \rho_\alpha e_\alpha\right),
\end{equation}
when ignoring the source term of $\chi_E$ in Eq. \eqref{eq:chi_E_evolution}.
To balance out the energy imbalance arising from this source term, we expand the bracket with new anti-symmetric terms that induce the correct source term for the evolution equation of $\chi_E$.
When adding the following anti-symmetric form to the overall bracket
\begin{equation}
    \label{eq:chi_E_bracket_addition}
    \frac{1}{\epsilon_0} \sum_\alpha \left(\gamma_\alpha - 1\right) c_E \int_\Omega \frac{q_\alpha}{m_\alpha} \frac{\rho_\alpha^2}{p_\alpha} \left(\bigpartialderivvar{F}{\chi_E} \bigpartialderivvar{G}{\rho_\alpha \sigma_\alpha} - \bigpartialderivvar{G}{\chi_E} \bigpartialderivvar{F}{\rho_\alpha \sigma_\alpha}\right),
\end{equation}
we obtain the correct source term for $\chi_E$.
To maintain anti-symmetry and therefore energy conservation this term also adds source terms to the entropies of the fluids
\begin{equation}
    S^1_\alpha = -\left(\gamma_\alpha - 1\right) c_E \frac{q_\alpha}{m_\alpha} \frac{\rho_\alpha^2}{p_\alpha} c^2 \chi_E.
\end{equation}
Similar to the energy source terms in Eq. \eqref{eq:total_energy_source_term}, this term cannot be sign-controlled due to the erratic behavior of $\chi_E$.
Alternatively one can replace $\frac{q_\alpha}{m_\alpha}$ with $\frac{\rho_c}{\overline{\rho}}$ with $\overline{\rho} = \sum_\alpha \rho_\alpha$ in Eq. \eqref{eq:chi_E_bracket_addition} to obtain
\begin{equation}
    S^2_\alpha = -\left(\gamma_\alpha - 1\right) c_E \frac{\rho_c}{\overline{\rho}} \frac{\rho_\alpha^2}{p_\alpha} c^2 \chi_E.
\end{equation}
Both variants restore the conservation of the mathematical entropy.
The first variant has the advantage over the second variant that it does not contain any coupling between all the fluids in the source term of a fluid variable.
However it has the drawback that the source term correction of the entropies can be too aggressive.
If the overall charge density is zero because fluids of the opposite charge cancel each other out, the first variant will still change the fluid entropies even though the source term for $\chi_E$ is zero.
The second variant does also vanish in this case and does not change the entropy unnecessarily.
In the numerical tests in section 4 we will use the second variant.
\\

\section{Numerical Method}

In this section we want to derive a Discontinuous Galerkin scheme for the 5-moment system which conserves the mathematical entropy, which in this case is also the system energy.
For this purpose we will present in part 3.1 the nodal Discontinuous Galerkin Spectral Element Method (DGSEM), which is a DG scheme on quadrilateral or hexahedral meshes based on tensor product polynomials on the Legendre-Gauss-Lobatto (LGL) nodes.
Then we extend this scheme to conserve or dissipate a chosen mathematical entropy of the system using the so-called flux-differencing ansatz, which uses entropy-conservative volume fluxes in addition to the surface fluxes.
In part 3.2 we will then derive the necessary energy-conservative numerical flux for the compressible Euler equations in entropy form to formulate the fully energy-conservative DGSEM scheme.
When deriving the method we will follow \cite{Kopriva2009} and \cite{Gassner2016}.
\subsection{Flux-differencing DGSEM}

Let 
\begin{equation}
    \bigpartialderiv{\tilde{u}}{t} + \nabla \cdot \tilde{F}(\tilde{u}) = S(\tilde{u}),
\end{equation}
be a hyperbolic balance law on a domain $[0,T] \times \Omega \subset [0,T] \times \mathbb{R}^N$, where $\Omega$ is compact.
For simplicity we only consider one balance law, but the scheme can be extended to systems by discretizing every balance law of the system in the same manner.
We further assume that we have a partition $\{K_i\}_{i = 1}^m$ into line (in 1D), quadrilateral (in 2D), or hexahedral (in 3D) elements, which can be curvilinear.
For each element we transform the balance law to the reference element $R \vcentcolon = [-1,1]^3$
\begin{equation}
	J u_t + \nabla \cdot F(u) = J S(u),
\end{equation}
 with
\begin{equation}
	F_i \vcentcolon = J a_i \cdot \tilde{F} \qquad i \in \{1,2,3\},
\end{equation}
where $J$ is the determinant of the Jacobian matrix of the mapping and the $a_i$ are the contravariant vectors.
On each element we discretize the equations with a tensor product polynomial of degree $N$ in each direction.
We use the Legendre-Gauss-Lobatto (LGL) nodes $\{\xi_i\}_{i = 0}^N$ and quadrature weights $\{\omega_i\}_{i = 0}^N$ to define the numerical quadrature and the basis functions in 1D.
In 1D the basis functions are the Lagrange polynomials on the LGL nodes $\{l_i\}_{i = 0}^N$.
In 2D and 3D the quadrature points are all the points arising from the combination of the LGL nodes in each direction and the corresponding quadrature weights and basis functions are the product of the one-dimensional ones.
For the discretization we define our $(N+1) \times (N+1)$ matrix operators in 1D as
\begin{align}
	\underline{M}^{\text{1D}}_{i,j} &= \delta_{i,j} \omega_i, \\
	\underline{D}^{\text{1D}}_{i,j} &= \bigpartialderiv{l_j}{\xi}(\xi_i),\\
	\underline{B}^{\text{1D}}_{i,j} &= \delta_{i,N} \delta_{j,N} - \delta_{i,0}\delta_{j,0},
\end{align}
where $\delta_{i,j}$ is the Kronecker delta.
Here $\underline{M}^{\text{1D}}$ is the mass matrix, $\underline{D}^{\text{1D}}$ the derivative matrix, and $\underline{B}^{\text{1D}}$ the boundary matrix.
The LGL operators fulfill the Summation by Parts (SBP) property
\begin{equation}
	\left(\underline{D}^{\text{1D}}\right)^T \underline{M}^{\text{1D}} + \underline{M}^{\text{1D}} \underline{D}^{\text{1D}} = \underline{B}^{\text{1D}},
\end{equation}
which we will later use to derive the entropy-conservative form of the scheme.
With the Kronecker product denoted with $\otimes$, we can define the higher dimensional mass matrices as
\begin{align}
	\underline{M} &= \underline{M}^{\text{1D}} \otimes \underline{M}^{\text{1D}} \otimes \underline{M}^{\text{1D}},\\
	\underline{M}_{\xi} &= \underline{M}^{\text{1D}} \otimes  \underline{I}_{N+1} \otimes  \underline{I}_{N+1},\\
	\underline{M}_{\eta} &= \underline{I}_{N+1} \otimes \underline{M}^{\text{1D}} \otimes  \underline{I}_{N+1},\\
	\underline{M}_{\zeta} &=  \underline{I}_{N+1} \otimes  \underline{I}_{N+1} \otimes \underline{M}^{\text{1D}},
\end{align}
where the $\underline{I}_{N+1}$ is the $(N+1) \times (N+1)$ identity matrix.
Analogously we define the derivative operators
\begin{align}
	\underline{D}_{\xi} &= \underline{D}^{\text{1D}} \otimes  \underline{I}_{N+1} \otimes  \underline{I}_{N+1},\\
	\underline{D}_{\eta} &= \underline{I}_{N+1} \otimes \underline{D}^{\text{1D}} \otimes  \underline{I}_{N+1},\\
	\underline{D}_{\zeta} &=  \underline{I}_{N+1} \otimes  \underline{I}_{N+1} \otimes \underline{D}^{\text{1D}},
\end{align}
and the boundary operators
\begin{align}
	\underline{B}_{\xi} &= \underline{B}^{\text{1D}} \otimes  \underline{I}_{N+1} \otimes  \underline{I}_{N+1},\\
	\underline{B}_{\eta} &= \underline{I}_{N+1} \otimes \underline{B}^{\text{1D}} \otimes  \underline{I}_{N+1},\\
	\underline{B}_{\zeta} &=  \underline{I}_{N+1} \otimes  \underline{I}_{N+1} \otimes \underline{B}^{\text{1D}}.
\end{align}
To derive our scheme, we interpolate both the function and flux with the Lagrange polynomials.
Then we multiply with the same basis functions and integrate over each element to obtain the variational equation.
\begin{equation}
	\begin{split}
		\int_{R} \sum_{i,j,k = 0}^N J^{i,j,k} \bigpartialderiv{u^{i,j,k}}{t}(t) l_i(\xi) l_j(\eta) l_k(\zeta) l_s(\xi) l_t(\eta) l_u(\zeta) \\
		+ \int_{R} \sum_{i,j,k = 0}^N F_1^{i,j,k}(t)\bigpartialderiv{l_i}{\xi}(\xi)l_j(\eta) l_k(\zeta) l_s(\xi) l_t(\eta) l_u(\zeta)\\
		+ \int_{R} \sum_{i,j,k = 0}^N F_2^{i,j,k}(t)l_i(\xi) \bigpartialderiv{l_j}{\eta}(\eta) l_k(\zeta) l_s(\xi) l_t(\eta) l_u(\zeta)\\
		+ \int_{R} \sum_{i,j,k = 0}^N F_3^{i,j,k}(t)l_i(\xi) l_j(\eta) \bigpartialderiv{l_k}{\zeta}(\zeta) l_s(\xi) l_t(\eta) l_u(\zeta)\\
		= \int_{R} \sum_{i,j,k = 0}^N J^{i,j,k} S^{i,j,k}(t) l_i(\xi) l_j(\eta) l_k(\zeta) l_s(\xi) l_t(\eta) l_u(\zeta),
	\end{split}
\end{equation}
for all $s,t,u \in \{0,\dots,N\}$.
Here we denote the nodal values with $J^{i,j,k}$, $u^{i,j,k}$, $F_r^{i,j,k}$, and $S^{i,j,k}$.
We will omit the arguments of the functions and coefficients for brevity from here on.
We integrate by parts, replacing the interface flux with a numerical flux $F^{num}$, taking values from both sides of the interface and the physical normal vector $\vec{n}$ as arguments.
Then we use the collocation LGL quadrature and obtain the weak form of the DGSEM
\begin{equation}
	\begin{split}
		\textbf{J} \circ \bigpartialderiv{}{t}\textbf{u} 
		= - \underline{M}_{\xi}^{-1} \underline{B}_{\xi} \textbf{F}_1^{num} - \underline{M}_{\eta}^{-1} \underline{B}_{\eta} \textbf{F}_2^{num} - \underline{M}_{\zeta}^{-1} \underline{B}_{\zeta} \textbf{F}_3^{num} \\
		+ \underline{M}^{-1} \underline{D}^T_{\xi} \underline{M} \textbf{F}_1 + \underline{M}^{-1} \underline{D}^T_{\eta} \underline{M} \textbf{F}_2 + \underline{M}^{-1} \underline{D}^T_{\zeta} \underline{M} \textbf{F}_3
		+ \textbf{J} \circ \textbf{S},
	\end{split}
\end{equation}
where the letters in bold represent the assembled vectors of the degrees of freedom and $\circ$ represents the component-wise products of two vectors.
The weak form is equivalent to the strong form of the DGSEM due to the SBP property
\begin{equation}
	\label{eq:DGSEM_strong_form}
	\begin{split}
		\textbf{J} \circ \bigpartialderiv{}{t}\textbf{u} 
		= - \underline{M}_{\xi}^{-1} \underline{B}_{\xi} \left(\textbf{F}_1^{num} - \textbf{F}_1\right) - \underline{M}_{\eta}^{-1} \underline{B}_{\eta} \left(\textbf{F}_2^{num} - \textbf{F}_2\right) \\ - \underline{M}_{\zeta}^{-1} \underline{B}_{\zeta} \left(\textbf{F}_3^{num} - \textbf{F}_3\right)
		- \underline{D}_{\xi} \textbf{F}_1 - \underline{D}_{\eta} \textbf{F}_2 - \underline{D}_{\zeta} \textbf{F}_3
		+ \textbf{J} \circ \textbf{S}.
	\end{split}
\end{equation}
Based on the work of Fisher and Carpenter \cite{Fisher2013}, Gassner et al. \cite{Gassner2016} derived an entropy-conservative generalization of the DGSEM for a chosen entropy.
Fisher and Carpenter have shown that due to the SBP property we have
\begin{equation}
	\sum_{m = 0}^N \underline{D}^{1D}_{i,m} \textbf{F}_1^{m,j,k} =  \frac{\overline{F}^{(i+1),j,k}_1 - \overline{F}^{i,j,k}_1}{\omega_{i}},
\end{equation}
where $\overline{F}_1$ are consistent auxiliary fluxes.
This analogously holds in the other directions.
We also have the identity
\begin{equation}
	\sum_{m = 0}^N \underline{D}^{1D}_{i,m} \textbf{F}_1^{m,j,k} = 2 \sum_{m = 0}^N \underline{D}^{1D}_{i,m} \textbf{F}^{i,m}_{1,c},
\end{equation}
where
\begin{equation}
	\textbf{F}^{i,m}_{1,c} \vcentcolon = \frac{1}{2}(\textbf{F}_1^{m,j,k} + \textbf{F}_1^{i,j,k}),
\end{equation}
is the central flux between the points $(\xi_i,\eta_j,\zeta_k)$ and $(\xi_m,\eta_j,\zeta_k)$.
Then according to \cite{Fisher2013} and \cite{Gassner2016} we can generalize the DGSEM by replacing $\textbf{F}_{1,c}$ with a symmetric, consistent and entropy-conservative flux, which yields a high-order entropy-conservative approximation, when combined with an entropy-conservative surface flux $F_{1,EC}$
\begin{equation}
	 2 \sum_{m = 0}^N \underline{D}^{1D}_{i,m} \textbf{F}^{i,m}_{1,EC} = \frac{\overline{F}^{(i+1),j,k}_{1,EC} - \overline{F}^{i,j,k}_{1,EC}}{\omega_{i}} \approx \sum_{m = 0}^N \underline{D}^{1D}_{i,m} \textbf{F}_1^{m,j,k}.
\end{equation}
We remark that volume and surface flux do not have to be the same.
Replacing the derivative terms in the strong form DGSEM Eq. \eqref{eq:DGSEM_strong_form} with the flux differencing form and choosing appropriate entropy-conservative fluxes, we obtain an entropy-conservative generalization of the DGSEM.
\subsection{Energy-conservative flux for the Euler equations}
To obtain a scheme conserving the total energy and mathematical entropy of the system we do need to derive an entropy-conservative numerical flux for the 5-moment system.
However, this task reduces to deriving an energy-conservative flux for the GLM-Maxwell equations and the compressible Euler equations in entropy form separately, since the source terms of the energy cancel out point-wise and the different fluids and the GLM-Maxwell equations only interact via source terms.
A sufficient condition for a flux to be entropy-conservative is the Tadmor condition \cite{Tadmor2003}
\begin{equation}
	\label{eq:Tadmor_condition}
	\llbracket w \rrbracket \cdot F^{\text{num}} - \llbracket \psi \rrbracket = 0.
\end{equation}
Here $w$ is the vector of the entropy variables, $\psi$ is the potential of the system flux in entropy variables, and $\llbracket \cdot \rrbracket$ denotes the jump between left- and right-sided values.
It is straightforward to verify via the Tadmor condition that the central flux 
\begin{equation}
    F_c(U_l, U_r, \vec{n}) = \frac{1}{2}\left(F_{EM}(U_l) + F_{EM}(U_r)\right) \cdot \vec{n},
\end{equation}
is entropy-conservative for the quadratic energy as the mathematical entropy.
Therefore, only the numerical flux for the compressible Euler equations in entropy form has to be derived.
To derive this flux we note that the first four equations Eqs. \eqref{eq:mass_equation} and \eqref{eq:momentum_equation} are the same in both formulations of the Euler equations.
For the energy-form of the compressible Euler equations there already exist entropy-conservative fluxes for the entropy function $s_\alpha$ from Eq. \eqref{eq:thermodynamic_entropy}.
Therefore we adopt the first four components of the flux function from one such flux, the entropy-conservative and kinetic-energy-preserving flux from Ranocha \cite{Ranocha2020} and choose the fifth component to fulfil the Tadmor condition in Eq. \eqref{eq:Tadmor_condition} for the fluid energy as the mathematical entropy.
The potential of the entropy flux in system variables is
\begin{equation}
	\psi = p \vec{v}.
\end{equation}
Inserting this, the entropy variables in Eqs. \eqref{eq:entropy_var_density}-\eqref{eq:entropy_var_entropy}, and the numerical flux with the yet to be determined fifth component into the Tadmor condition Eq. \eqref{eq:Tadmor_condition}, we have an equation that we can solve for the fifth flux component, though the solution is not necessarily unique. 
One of the possible solutions is the numerical flux function
\begin{align}
    F_\rho &= \{\rho\}_{log} \{\vec{v}\cdot \vec{n}\}, \\
    F_{\rho v_1} &= \{\rho\}_{log} \{\vec{v}\cdot \vec{n}\} \{v_1\} + \{p\} n_1,\\
    F_{\rho v_2} &= \{\rho\}_{log} \{\vec{v}\cdot \vec{n}\} \{v_2\} + \{p\} n_2,\\
    F_{\rho v_3} &= \{\rho\}_{log} \{\vec{v}\cdot \vec{n}\} \{v_3\} + \{p\} n_3,\\
    F_{\rho \sigma} &= \{\rho\}_{log} \{\vec{v}\cdot \vec{n}\} \left(-\gamma - \left(\gamma - 1\right) \{\ln{\rho}\} + \Big\langle\frac{p}{\rho}\Big\rangle \right) + \left(\gamma - 1\right) \{\rho\} \{\vec{v}\cdot \vec{n}\},
\end{align}
with
\begin{equation}
    \{x\} \vcentcolon = \frac{1}{2} \left(x_l + x_r\right); \hspace{0.2cm} \{x\}_{log} \vcentcolon = \frac{x_l - x_r}{\ln{x_l} - \ln{x_r}}; \hspace{0.2cm} \langle x \rangle \vcentcolon = \frac{x_l \ln{x_l} - x_r \ln{x_r}}{x_l - x_r}, 
\end{equation}
with removable singularities $\{x\}_{log} = x$ and $\langle x \rangle = 1 + \ln{x}$ for $x_l = x_r = x$.

\section{Numerical Tests}

In the following numerical simulations we will always use the central flux for GLM-Maxwell and the derived energy-conservative flux for the Euler equations as the volume flux in the flux-differencing form. The surface flux however can vary and will be stated in each subsection.
The numerical scheme is implemented in the Julia framework Trixi.jl \cite{ranocha2022adaptive, schlottkelakemper2021purely}, which we will use in all tests.
All tests use a 2D domain but with all three momentum and field variables, by assuming the solution is constant in the z-direction.
For time integration we use, unless otherwise stated, the five stage, fourth order, low storage Runge-Kutta scheme by Carpenter and Kennedy \cite{Carpenter1994} (page 13, solution 3) implemented in the Julia framework OrdinaryDiffEq.jl \cite{Rackauckas2017}.

\subsection{Convergence Test}

Our first test case is a convergence test via the method of manufactured solutions on the domain $\Omega = [-1,1]^2$ with periodic boundary conditions. 
We test the convergence with one species and show the convergence rates for the variables $\rho$, $\rho v_2$, and $B_3$, however the other variables show similar behavior.
We use a polynomial degree of $3$ and test the order of convergence with both the energy-conservative flux and the local Lax-Friedrichs flux
\begin{equation}
    F(U_l,U_r,\vec{n}) = \frac{1}{2}\left(F(U_l) + F(U_r)\right) \cdot \vec{n} - \frac{|\lambda_{max}|}{2} \left(U_r - U_l\right),
\end{equation}
where $\lambda_{max}$ is the maximum wave speed by absolute value.
Here we do not distinguish between the wave speeds of the Euler and the GLM-Maxwell part of the system and use the light speed $c = 10$ with GLM speed factors $l_E = l_B = 1$.
We use a CFL of $0.5$, from which we obtain the time-step $\Delta t$ via the formula
\begin{equation}
    \Delta t = \text{CFL} \frac{2}{|\lambda_{max}|(N+1)},
\end{equation}
where $N$ is the polynomial degree and the factor in the denominator accounts for the node spacing inside each DG element.
Table \ref{tbl:eoc_l2_ec_flux} shows the results for the energy-conservative flux used both for the volume and the surface flux.
The order of convergence is $3$, which is one lower than one would expect.
This has been observed before for non-dissipative surface fluxes for the DGSEM scheme in Hindenlang et al. \cite{Hindenlang2020}.
For the local Lax-Friedrichs flux as surface flux however we have a dissipative term and obtain the expected order of convergence, as seen in Table \ref{tbl:eoc_l2_rusanov_flux}.
\begin{table}
    \centering
    \begin{tabular}{c|c|c|c|c|c|c}
         Elements & $\rho$ Error & $\rho$ EOC & $\rho v_2$ Error & $\rho v_2$ EOC & $B_3$ Error & $B_3$ EOC  \\
         $4^2$ & $9.13e-03$ & - & $5.38e-02$ & - & $8.50e-04$ & -\\
         $8^2$ & $3.20e-03$ & $1.51$ & $3.72e-03$ & $3.85$ & $1.01e-04$ & $3.08$ \\
         $16^2$ & $4.12e-04$ & $2.96$ & $6.24e-04$ & $2.58$ & $1.08e-05$ & $3.23$ \\
         $32^2$ & $9.48e-05$ & $2.12$ & $7.18e-05$ & $3.12$ & $1.37e-06$ & $2.98$\\
         $64^2$ & $1.14e-05$ & $3.05$ & $8.11e-06$ & $3.15$ & $1.73e-07$ & $2.99$\\
         $128^2$ & $1.38e-06$ & $3.05$ & $9.92e-07$ & $3.03$ & $2.16e-08$ & $3.00$\\
         $256^2$ & $1.71e-07$ & $3.01$ & $1.23e-07$ & $3.01$ & $2.70e-09$ & $3.00$\\
    \end{tabular}
    \caption{$L^2$ error and EOC for the energy-conservative flux for both surface and volume}
    \label{tbl:eoc_l2_ec_flux}
\end{table}
\begin{table}
    \centering
    \begin{tabular}{c|c|c|c|c|c|c}
         Elements & $\rho$ Error & $\rho$ EOC & $\rho v_2$ Error & $\rho v_2$ EOC & $B_3$ Error & $B_3$ EOC  \\
         $4^2$ & $6.44e-03$ & - & $5.13e-02$ & - & $9.23e-04$ & -\\
         $8^2$ & $2.44e-03$ & $1.40$ & $3.46e-03$ & $3.89$ & $5.78e-05$ & $4.00$ \\
         $16^2$ & $2.84e-04$ & $3.10$ & $7.85e-04$ & $2.14$ & $5.28e-06$ & $3.45$ \\
         $32^2$ & $7.00e-05$ & $2.02$ & $4.79e-05$ & $4.04$ & $3.64e-07$ & $3.86$\\
         $64^2$ & $3.48e-06$ & $4.33$ & $2.56e-06$ & $4.23$ & $2.52e-08$ & $3.85$\\
         $128^2$ & $2.81e-07$ & $3.63$ & $1.43e-07$ & $4.16$ & $1.63e-09$ & $3.95$\\
         $256^2$ & $2.15e-08$ & $3.71$ & $8.21e-09$ & $4.12$ & $1.04e-10$ & $3.97$\\
    \end{tabular}
    \caption{$L^2$ error and EOC for the energy-conservative flux for the volume and Lax-Friedrichs for the surface}
    \label{tbl:eoc_l2_rusanov_flux}
\end{table}

\subsection{Energy-Conservation Test}

\begin{figure}[h]
    \centering
    \includegraphics[width = 0.9\textwidth]{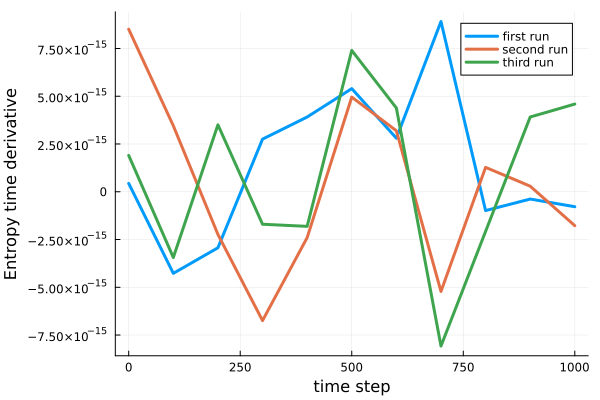}
    \caption{Semi-discrete time derivative of the mathematical entropy every $100$ time steps. All values are zero up to machine precision rounding errors.}
    \label{fig:semidiscrete_entropy_time_derivative}
\end{figure}

To test the energy conservation of the scheme, we use the energy-conservative flux for both surface and volume and run the scheme several times with random initial data in each LGL node.
The domain is $\Omega = [-1,1]^2$.
We use periodic boundary conditions, a light speed of $c = 10$ and a permittivity of $\epsilon_0 = 0.01$
for random initial data, and run the scheme until it crashes.
We choose a very small CFL of $0.001$, since the scheme is not stable for random initial data.
Since we do not use an entropy-conservative time integration scheme, we plot the semi-discrete time derivative every $100$ time steps for three runs for the first $1000$ time steps in Figure \ref{fig:semidiscrete_entropy_time_derivative}.
We see that all the semi-discrete time derivatives of the mathematical entropy vanish up to rounding errors, confirming the theoretical property of the scheme to semi-discretely preserve the mathematical entropy.

\subsection{Orszag-Tang Vortex}

\begin{figure}
    \centering
    \includegraphics[width=\textwidth]{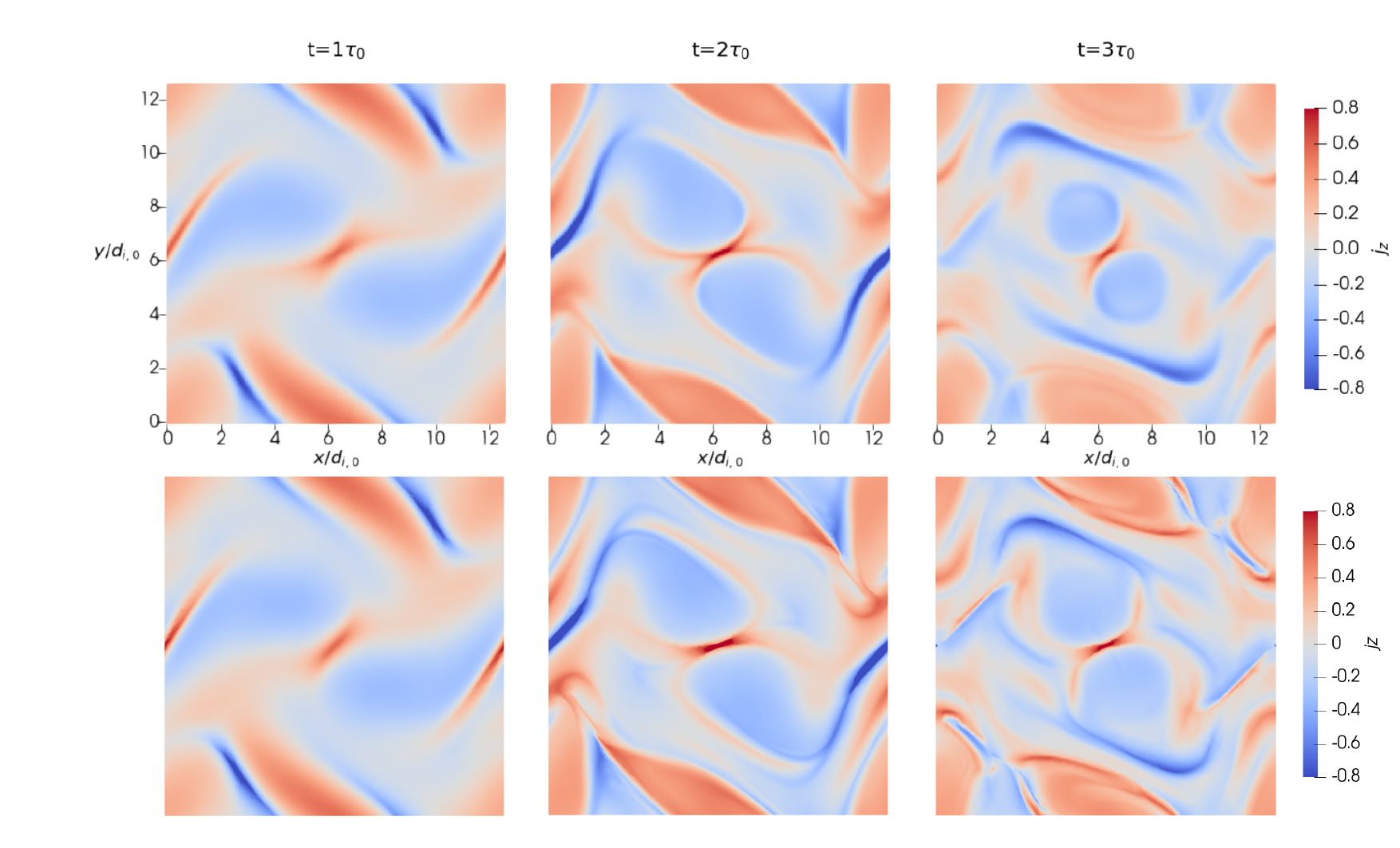}
    \caption{Side-by-side comparison showing the results of our scheme at the bottom compared with the results of the scheme in Grünwald et al. \cite{Grunwald2027} at the top. Results are shown from left to right at times $T = 10$, $T = 20$ and $T = 30$, and are clamped to $[-0.8, 0.8]$.}
    \label{fig:orszag_tang_comparison}
\end{figure}

In this test case we simulate an Orszag-Tang vortex variant taken from kinetic simulation examples in Grünwald et al. \cite{Grunwald2027}, originally Grošelj et al. \cite{Grošelj_2017}.
We have electrons and ions as the two species, denoted with subscripts $e$ and $i$ respectively.
We choose a mass ratio $\frac{m_e}{m_i} = 0.04$, cleaning speed factors $l_E = l_B = 1$ and light speed $c = 10$, which is a lower light speed than $c = 18.174$, which is the one used in Grünwald et al. 
The light speed is lowered for stability reasons, given that we do not have effective dissipation mechanisms for this system yet.
As in the comparison setup, we set the magnetic permeability $\mu_0 = 1$ and the temperatures as $T_i = T_e = 0.05$.
The complete initial condition is listed in Appendix A.
We simulate on the domain $[0, L]^2$ with $L = 4 \pi$ to end time $T = 30$. 
We choose polynomial degree $N = 2$ for the simulation and use the energy-conservative flux in the volume and the local Lax-Friedrichs flux with $l_E c$ as the highest wave speed to add some energy dissipation to stabilize the simulation.
To deal with shocks, we also use Hennemann-Gassner cell-wise blending with a first order Finite Volume scheme (see \cite{Hennemann2021}) using the local Lax-Friedrichs flux.
We also use the Hennemann-Gassner indicator for adaptive mesh refinement, which can refine cells locally up to three times.
We start with a resolution of $128 \times 128 = 16384$ cells and end the simulation with about $50000$ cells.
We use a fourth order, nine stage, low storage error adaptive Runge-Kutta method by Ranocha et al. \cite{Ranocha2022} for time integration.
We compare with the second order Active Flux simulations in Grünwald et al.
In Figure \ref{fig:orszag_tang_comparison} we plot the z-component of the current density at times $T = 10$, $20$, and $30$ (shown from left to right).
At the top we show the reference Active Flux simulations using a resolution of $128^2 \times 20^3$ in phase space, meaning that we start with the same spatial resolution, though end up more refined towards the end.
We observe good agreement in the simulation features. 
Notable differences are the angle of the vortex in the center and the regions right above and below the center vortex.
In our simulation these regions are opened up, while they form closed regions in the kinetic Active Flux simulation.
Both the angle and the regions in our simulation agree with corresponding kinetic and fluid simulation results in \cite{Allmann2022}, though the setup there differs slightly, featuring among other things a doubled region length in each dimension and a higher mass ratio of electrons and ions.

\section{Conclusion}

We have re-formulated the multi-fluid 5-moment Vlasov-Maxwell system with GLM divergence cleaning into a form using the thermodynamical entropy instead of the energy as a conserved variable.
For this system, we have, inspired by the component Poisson brackets, derived two variants of a source term correction for the thermodynamical entropy, ensuring that the system conserves its total energy.
Since the source term corrections are proportional to the electric field Lagrange multiplier, they tend towards zero as the numerical error decreases.
Otherwise the thermodynamical entropies of the fluids are conserved by design.
We have further shown that the total energy density is a mathematical entropy for the overall system and derived a new numerical flux for the compressible Euler equations in entropy form that is energy-conservative.
Used in the flux-differencing form of the DGSEM, this yields a semi-discretely energy-conservative scheme.
We then verified the convergence order and the semi-discrete energy conservation of the scheme numerically and compared the scheme on the Orszag-Tang vortex benchmark test with other simulations, finding good agreement.
However the scheme as it stands suffers from oscillations due to shocks.
It further lacks a deliberate sign-definite non-conservative mechanism for the thermodynamical fluid entropies, which should not be conserved in the presence of shocks.
These are possible future research directions.

\section*{Declarations}

\paragraph{Conflicts of Interest} The authors declare that there are no conflicts of interest.

\paragraph{CRediT authorship contribution statement} 

Daniel Bach: Investigation, Methodology, Formal Analysis, Software, Writing – original draft, Writing – review \& editing. Gregor Gassner: Conceptualization, Writing – review \& editing, Funding acquisition, Project administration.

\paragraph{Data Availability} A reproducibility repository can be accessed under \url{https://github.com/dlbach/paper_2026_entropy_5moment_dgsem}.

\paragraph{Funding}
Gregor J. Gassner and Daniel Bach acknowledge funding from the German Research Foundation DFG through the research unit ``SNuBIC'' (DFG-FOR5409).

\appendix

\section{Complete Initial Condition for the Orszag-Tang Vortex}
The simulation parameters are:
\begin{align*}
    c &= 10, \text{ }\mu_0 = 1, \text{ }\epsilon_0 = \frac{\mu_0}{c^2} = 0.01,\\ 
    \delta_u &= \delta_B = 0.2,\\
    q_i &= -q_e = 1,\\
    m_i &= 1, \text{ } m_e = 0.04,\\
    B_0 &= 1,\\
    L &= 4\pi.
\end{align*}
The initial condition for all $18$ variables is:
\begin{align*}
    \rho_i(x,y) &= 1,\\
    \rho_e (x,y) &= 0.04 \left(1 + \frac{1}{l_E} \frac{2 \pi}{L} \delta_u B_0 \epsilon_0 \left(\cos\left(\frac{2 \pi x}{L} \right) + \cos\left(\frac{2 \pi y}{L} \right)\right)\right), \\
    \rho v_{1,\alpha}(x,y) &=  -\delta_u  \sin\left(\frac{2 \pi y}{L}\right)  \rho_\alpha,\\
    \rho v_{2,\alpha}(x,y) &=  \delta_u  \sin\left(\frac{2 \pi x}{L}\right)  \rho_\alpha,\\
    \rho v_{3,i}(x,y) &=  0,\\
    \rho v_{3,e}(x,y)& = -\frac{2 \pi}{L}  \delta_B \mu_0  \left(2  \cos\left(\frac{4 \pi x}{L}\right) + \cos\left(\frac{2 \pi y}{L} \right)\right)  \rho_e, \\
    p_i(x,y) &= p_e(x,y) = 0.05, \\
    E_1(x,y) &= -\delta_u  B_0  \sin\left(\frac{2 \pi x}{L}\right),\\
    E_2(x,y) &= -\delta_u  B_0 \sin\left(\frac{2 \pi y}{L}\right),\\
    E_3(x,y) &= 0,\\
    B_1(x,y) &= -\delta_B  B_0  \sin\left(\frac{2 \pi y}{L}\right), \\
    B_2(x,y) &= \delta_B B_0  \sin\left(\frac{4 \pi x}{L}\right), \\
    B_3(x,y) &= B_0, \\
    \chi_E(x,y) &= \chi_B(x,y) = 0. \\
\end{align*}

\printbibliography

\end{document}